\documentclass[11pt,a4paper]{article}
\usepackage[T1]{fontenc}
\usepackage[utf8]{inputenc}
\usepackage[english]{babel}
\usepackage{lmodern}
\usepackage{amsmath,amssymb,amsthm}
\usepackage{enumitem}
\usepackage[margin=2.6cm]{geometry}
\usepackage[hidelinks]{hyperref}

\numberwithin{equation}{section}
\newtheorem{theorem}{Theorem}[section]
\newtheorem{lemma}[theorem]{Lemma}
\theoremstyle{definition}
\newtheorem{remark}[theorem]{Remark}

\newcommand{\R}{\mathbb{R}}
\newcommand{\dive}{\operatorname{div}}
\newcommand{\tr}{\operatorname{tr}}
\newcommand{\adj}{\operatorname{adj}}
\newcommand{\dx}{\,dx}

\title{A Bernstein property for variational integrals\\ of linear growth in the plane}
\author{Martin Fuchs}
\date{}

\begin{document}
\maketitle

\begin{abstract}
\noindent We consider entire solutions $u\colon\R^2\to\R$ of the Euler--Lagrange equation $\dive(\nabla f(\nabla u))=0$ associated with the variational integral $\int_\Omega f(\nabla u)\dx$, where $f\colon\R^2\to\R$ is a strictly convex density of linear growth which is not assumed to be of radial structure. We show that $u$ must be an affine function, provided that $\int_0^\infty (1+r)^{-1}\max_{|p|=r}D^2f(p)(p,p)\,dr<\infty$. For radial densities $f(p)=g(|p|)$ this requirement reduces to the known condition $\int_0^\infty r\,g''(r)\,dr<\infty$.
\end{abstract}



\section{Introduction}

Bernstein's classical theorem on nonparametric minimal surfaces states that the affine functions are the only solutions $u\in C^2(\R^2)$ of the minimal surface equation
\begin{equation}\label{eq:mse}
\dive\biggl(\frac{\nabla u}{\sqrt{1+|\nabla u|^2}}\biggr)=0
\end{equation}
that are defined on the whole plane. In other words, an entire minimal graph in $\R^3$ is a plane. The result goes back to \cite{Be1}; a complete proof, which also covers certain equations related to \eqref{eq:mse}, can be found in \cite{Be2}.

Since \eqref{eq:mse} is the Euler--Lagrange equation of the area functional, it is natural to ask which other variational integrals of linear growth share this Bernstein property. For parametric integrands satisfying suitable ellipticity conditions, positive answers were given by Bers \cite{Bers}, Finn \cite{Finn}, Jenkins \cite{Jenkins} and Simon \cite{Simon}. In the nonparametric setting, the case of densities with radial structure has been mainly investigated, that is, the equation
\begin{equation}\label{eq:radial}
\dive\biggl(\frac{g'(|\nabla u|)}{|\nabla u|}\nabla u\biggr)=0\qquad\text{on }\R^2
\end{equation}
with a strictly convex function $g\in C^2([0,\infty))$ of linear growth such that $g'(0)=0$. Suppose that, with some exponent $\mu>1$ and a constant $c>0$, it holds
\begin{equation}\label{eq:mu}
g''(t)\le c\,(1+t)^{-\mu},\qquad t\ge0,
\end{equation}
where $\mu=3$ is the optimal choice for the minimal surface density $g(t)=\sqrt{1+t^2}$. From the work of Farina, Sciunzi and Valdinoci \cite{FSV} it follows that the Bernstein property holds for \eqref{eq:radial} if $\mu\ge3$; we refer to the formulation given in \cite{BF1}. A different approach is due to Mikljukov \cite{Mik}, who studies equations of minimal surface type by means of the geometry of the underlying surface. Based on his results it was shown in joint work with M.~Bildhauer \cite{FB} that the bound $\mu\ge3$ can be replaced by the weaker condition
\begin{equation}\label{eq:radint}
\int_0^\infty s\,g''(s)\,ds<\infty ,
\end{equation}
which is satisfied whenever $\mu>2$ in \eqref{eq:mu}. The theorem in \cite{FB} requires the stronger assumption $g$ and $u$ to be of class $C^3$ together with $g^{(3)}(0)=0$. If \eqref{eq:radint} is dropped, then \cite{FB} still contains a Bernstein result for solutions whose tangential derivative is suitably controlled. That \eqref{eq:radint} is a natural borderline is also indicated by the behaviour of the radially symmetric solutions of \eqref{eq:radial} investigated in \cite{BF2} and by the solvability of the Dirichlet problem in case that \eqref{eq:radint} is violated, see \cite{BBM}.

In the present paper we no longer assume that the density has radial structure. We consider functions $f\in C^2(\R^2)$ with $\nabla f(0)=0$ and suppose that there is a constant $c_1>0$ such that
\begin{equation}\label{eq:upper}
0\le D^2f(p)(q,q)\le c_1\frac{|q|^2}{1+|p|}\qquad\text{for all }p,q\in\R^2,
\end{equation}
and that
\begin{equation}\label{eq:pos}
0<D^2f(p)(q,q)\qquad\text{for all }p,q\in\R^2\setminus\{0\}.
\end{equation}
By Lemma~\ref{lem:growth} below we then have, with $M:=\pi c_1$ and a constant $c_2>0$,
\begin{equation}\label{eq:lemma}
|\nabla f(p)|\le M,\qquad f(p)-f(0)\ge c_2(|p|-1)\qquad\text{for all }p\in\R^2 .
\end{equation}
The substitute for \eqref{eq:radint} is formulated in terms of the function
\[
m(r):=\max_{|p|=r}D^2f(p)(p,p),\qquad r\ge0 ,
\]
which measures the second derivatives of $f$ in radial directions only. Our result reads as follows:

\begin{theorem}\label{thm:main}
Let $f\in C^2(\R^2)$ satisfy $\nabla f(0)=0$, \eqref{eq:upper} and \eqref{eq:pos}, and suppose in addition that
\begin{equation}\label{eq:int}
\int_0^\infty\frac{m(r)}{1+r}\,dr<\infty .
\end{equation}
Then every solution $u\in C^2(\R^2)$ of
\begin{equation}\label{eq:pde}
\dive\bigl(\nabla f(\nabla u)\bigr)=0\qquad\text{on }\R^2
\end{equation}
is an affine function.
\end{theorem}

We emphasize that Theorem~\ref{thm:main} does not require any a priori information on the solution $u$, such as growth conditions or bounds for certain derivatives, which enter several of the earlier results, compare, e.g., \cite{BF1} and Theorem~1.4 in \cite{FB}. This is achieved by working with cut-off functions depending on $(|x|^2+u^2)^{1/2}$ rather than on $|x|$, that is, by measuring distances on the graph of $u$. We note that this idea is inspired by the technique used for the proof of Theorem 1.4  in \cite{FSV}.

\begin{remark}\label{rem:radial}
\begin{enumerate}[label=(\alph*),leftmargin=*]
\item \emph{Radial case.} For $f(p)=g(|p|)$ we have $m(r)=r^2g''(r)$, and \eqref{eq:int} is equivalent to \eqref{eq:radint}, that is, to the condition from \cite{FB}. In contrast to \cite{FB}, only $C^2$ regularity of $f$ and $u$ is needed here, and $D^2f(0)$ may degenerate.
\item \emph{Sufficient condition.} If $D^2f(p)(p,p)\le c\,(1+|p|)^{-\varepsilon}$ for some $\varepsilon>0$, then \eqref{eq:int} is satisfied. For $f(p)=\sqrt{1+|p|^2}$ we have $m(r)=r^2(1+r^2)^{-3/2}$; thus the minimal surface equation \eqref{eq:mse} is obviously included.
\end{enumerate}
\end{remark}

\begin{remark}\label{rem:growth}
Note that under the hypotheses of Theorem~\ref{thm:main} the density $f$ is of linear growth, we refer to Section~\ref{sec:growth}.
\end{remark}

\begin{remark}\label{rem:example}
We give a nonradial example of a density $f$ to which Theorem~\ref{thm:main} applies. Let $h$ be positively $1$-homogeneous, positive and of class $C^2$ on $\R^2\setminus\{0\}$, and suppose that $h+h''>0$ on the unit circle, where $h''$ denotes the second derivative with respect to the angle. The function $h$ need not be even. Set $h(0):=0$ and
\[
f(p):=\bigl(1+h(p)^4\bigr)^{1/4}=\gamma(h(p)),\qquad \gamma(t):=(1+t^4)^{1/4}.
\]
For $p\ne0$ we have $D^2f=\gamma''(h)\,\nabla h\otimes\nabla h+\gamma'(h)\,D^2h$ with
\[
\gamma'(t)=t^3(1+t^4)^{-3/4},\qquad \gamma''(t)=3t^2(1+t^4)^{-7/4}.
\]
\begin{itemize}[leftmargin=*,itemsep=2pt]
\item \emph{Regularity and \eqref{eq:upper}:} We have $|D^2h(p)|\le C/|p|$. Hence $D^2f(p)\to0$ as $p\to0$, so that $f\in C^2(\R^2)$ with $\nabla f(0)=0$ and $D^2f(0)=0$, and $|D^2f(p)|\le C/|p|$ for large $|p|$.
\item \emph{Condition \eqref{eq:pos}:} Since $h+h''>0$, the matrix $D^2h(p)$ is positive semidefinite with kernel $\R p$. Hence, if $D^2f(p)(q,q)=0$, then $q=\lambda p$ and $0=\nabla h(p)\cdot q=\lambda h(p)$, that is, $q=0$.
\item \emph{Condition \eqref{eq:int}:} Since $D^2h(p)p=0$ and $\nabla h(p)\cdot p=h(p)$, we have
\[
D^2f(p)(p,p)=\gamma''(h)h^2=3h^4(1+h^4)^{-7/4}\le C(1+|p|)^{-3}.
\]
\end{itemize}
A simple choice is $h(p)=|p|+a\cdot p$ with $a\in\R^2$, $0<|a|<1$, for which $h+h''\equiv1$ on the unit circle; the corresponding density $f$ is not radial. In general, $f(tp)/t\to h(p)$ as $t\to\infty$. We note that the more obvious choice $\sqrt{1+h^2}$ is of class $C^2$ near the origin only if $h^2$ is a quadratic form.
\end{remark}

Our paper is organized as follows: Theorem~\ref{thm:main} is proved in Section~\ref{sec:proof}, and in Section~\ref{sec:growth} we discuss the growth properties of the density $f$ and establish \eqref{eq:lemma}.

\section{Proof of Theorem~\ref{thm:main}}\label{sec:proof}
We start by introducing some
\paragraph{Notation.}
Let the assumptions of Theorem~\ref{thm:main} hold and consider a solution $u\in C^2(\R^2)$ of \eqref{eq:pde}. Let $H:=D^2u$, $A:=D^2f(\nabla u)$, $V:=\nabla f(\nabla u)$ and $r:=|\nabla u|$. Then $V\in C^1(\R^2,\R^2)$, and we denote by $DV:=(\partial_jV_i)_{1\le i,j\le2}$ the Jacobian matrix of $V$, where $i$ is the row index and $j$ the column index; the same convention is used for other vector fields. The chain rule gives $DV=AH$ with the matrix product on the right-hand side. Since $\dive V=\tr(DV)$, equation \eqref{eq:pde} reads $\tr(AH)=0$. From \eqref{eq:upper}, \eqref{eq:lemma} and the convexity of $f$ (with $\nabla f(0)=0$) we obtain
\begin{gather}
|V|\le M,\label{eq:i}\\
V\cdot\nabla u\ge f(\nabla u)-f(0)\ge c_2(r-1),\qquad V\cdot\nabla u\ge 0,\label{eq:ii}\\
A\xi\cdot\xi\le \frac{c_1}{1+r}|\xi|^2\qquad\text{for all }\xi\in\R^2.\label{eq:iii}
\end{gather}
The proof then proceeds in several steps, which we briefly outline for the reader's convenience. In Step~1 we use equation \eqref{eq:pde} to show that the matrix $HAH$ is a multiple of $\adj A$, which is a special feature of the two-dimensional case. In Step~2 we differentiate \eqref{eq:pde} and test the resulting equations with the functions $\eta^2G_i(\nabla u)$, where $\eta$ is a cut-off function and $G$ is a vector field still at our disposal. A suitable choice of $G$, which is adapted to condition \eqref{eq:int}, leads in Step~3 to a Caccioppoli-type inequality for a nonnegative function $F$ that is quadratic in the second derivatives of $u$. In Step~4 we choose $\eta$ as a logarithmic cut-off function depending on $(|x|^2+u^2)^{1/2}$ and bound the right-hand side of this inequality by a weighted integral of $1+|\nabla u|$. The area-type estimate established in Step~5 shows that this bound tends to zero as the cut-off radius tends to infinity, hence $F\equiv0$. In Step~6 we conclude from $F\equiv0$ that $D^2u=0$ on the set $\{\nabla u\ne0\}$, and a connectedness argument finally yields that $u$ is affine.
\paragraph{Step 1: An algebraic identity.}
For symmetric $2\times2$ matrices $A,H$ we have
\begin{equation}\label{eq:alg}
HAH=\tr(AH)\,H-\det H\,\adj A .
\end{equation}
Indeed, if $A$ is invertible, one multiplies the Cayley--Hamilton identity
\[
(AH)^2=\tr(AH)\,AH-\det A\,\det H\,I
\]
from the left by $A^{-1}$; the general case follows by approximation. Since $\tr(AH)=0$, we get
\begin{equation}\label{eq:B}
B:=HAH=\delta\,\adj A,\qquad \delta:=-\det H .
\end{equation}
Since $H$ is symmetric, \eqref{eq:upper} implies
\[
B\xi\cdot\xi=A(H\xi)\cdot(H\xi)\ge0\qquad\text{for all }\xi\in\R^2,
\]
which means that the matrix $B$ is positive semidefinite. If $\nabla u\ne0$, then $A$ is positive definite by \eqref{eq:pos}, hence so is $\adj A$, and it follows that $\delta\ge0$. At points with $\nabla u=0$ the matrix $A$ may degenerate; there we will only use that $B$ is positive semidefinite, which gives $\tr B\ge0$.

\paragraph{Step 2: Testing the differentiated equation.}
For $\varphi\in C_c^\infty(\R^2)$ and $i\in\{1,2\}$ we have
\[
\int_{\R^2}\partial_i V\cdot\nabla\varphi\dx=-\int_{\R^2} V\cdot\nabla\partial_i\varphi\dx=0,
\]
and by mollification the left-hand side vanishes for all Lipschitz continuous functions $\varphi$ with compact support. Let $G\in C^1(\R^2,\R^2)$, and let $\eta\ge0$ be Lipschitz continuous with compact support. We choose $\varphi_i:=\eta^2G_i(\nabla u)$ and sum over $i$. If $e_i$ denotes the $i$-th unit vector, then $\partial_i V=AHe_i$ and $\nabla(G_i(\nabla u))=H(DG)^{T}e_i$ with $DG=DG(\nabla u)$. Writing also $G=G(\nabla u)$, we find
\begin{equation}\label{eq:test}
\int_{\R^2}\eta^2\tr\bigl(B(DG)^{T}\bigr)\dx=-2\int_{\R^2}\eta\,(AHG)\cdot\nabla\eta\dx .
\end{equation}
Here the Cauchy--Schwarz inequality for the bilinear form $A$ yields
\begin{equation}\label{eq:cs}
|(AHG)\cdot\nabla\eta|\le(BG\cdot G)^{1/2}(A\nabla\eta\cdot\nabla\eta)^{1/2}.
\end{equation}

\paragraph{Step 3: Choice of $G$.}
Let
\[
\omega(t):=\frac1{(1+t)^2}+\frac{m(t)}{1+t},\qquad
\psi(t):=\int_0^t\omega(s)\,ds,\qquad
G(p):=\psi(|p|)\frac{p}{|p|},\quad G(0):=0 .
\]
By \eqref{eq:int},
\[
\Omega:=\int_0^\infty\omega(s)\,ds<\infty,\qquad\text{so that }0\le \psi\le\Omega .
\]
For $p\ne0$ and $P:=|p|^{-2}\,p\otimes p$ we have
\[
DG(p)=\omega(|p|)\,P+\frac{\psi(|p|)}{|p|}\,(I-P).
\]
Since $\omega$ is continuous with $\omega(0)=1$, both $\omega(|p|)$ and $\psi(|p|)/|p|$ tend to $1$ as $p\to0$. Hence $G\in C^1(\R^2,\R^2)$ with $DG(0)=I$, and $DG$ is symmetric.

Let $F:=\tr(B\,DG(\nabla u))$. At points with $\nabla u\ne0$ let $\nu:=\nabla u/r$ and let $\tau\perp\nu$ be a unit vector. Since $(\adj A)\nu\cdot\nu=A\tau\cdot\tau$ and $(\adj A)\tau\cdot\tau=A\nu\cdot\nu$, we have there
\begin{align}
F&=\delta\Bigl[\omega(r)\,A\tau\cdot\tau+\frac{\psi(r)}r\,A\nu\cdot\nu\Bigr]\ge\omega(r)\,\delta\,A\tau\cdot\tau\ge0,\label{eq:F}\\
BG\cdot G&=\psi(r)^2\,\delta\,A\tau\cdot\tau\le\Omega^2\,\omega(r)^{-1}F.\nonumber
\end{align}
At points with $\nabla u=0$ we have $G=0$ and $F=\tr B\ge0$. Hence, everywhere it holds
\begin{equation}\label{eq:FG}
F\ge0,\qquad BG\cdot G\le\Omega^2\omega(r)^{-1}F .
\end{equation}
From \eqref{eq:test}, \eqref{eq:cs} and \eqref{eq:FG}, the Cauchy--Schwarz inequality for integrals gives
\begin{equation}\label{eq:cacc}
\int_{\R^2}\eta^2F\dx\le4\Omega^2\int_{\R^2}\omega(r)^{-1}A\nabla\eta\cdot\nabla\eta\dx .
\end{equation}

\paragraph{Step 4: Choice of the cut-off function.}
Let $\rho:=(|x|^2+u^2)^{1/2}$ and $R\ge2$. We set
\[
\eta:=\begin{cases}1,&\rho\le R,\\[2pt] \dfrac{\ln(R^2/\rho)}{\ln R},&R<\rho<R^2,\\[6pt] 0,&\rho\ge R^2.\end{cases}
\]
Since $\rho\ge|x|$, the function $\eta$ has compact support, and it is Lipschitz continuous. On $\{R<\rho<R^2\}$ we have
\[
\nabla\eta=-\frac{x+u\nabla u}{\rho^2\ln R}.
\]
From \eqref{eq:iii}, $|x|\le\rho$, $|u|\le\rho$ and $A\nabla u\cdot\nabla u\le m(r)$ it follows that
\[
A\nabla\eta\cdot\nabla\eta\le\frac{2}{\rho^2\ln^2R}\Bigl[\frac{c_1}{1+r}+m(r)\Bigr].
\]
By definition, $\omega(r)\ge(1+r)^{-2}$ and $\omega(r)\ge m(r)/(1+r)$, hence
\[
\omega(r)^{-1}\Bigl[\frac{c_1}{1+r}+m(r)\Bigr]\le(c_1+1)(1+r).
\]
Thus \eqref{eq:cacc} becomes
\begin{equation}\label{eq:prearea}
\int_{\R^2}\eta^2F\dx\le\frac{8\Omega^2(c_1+1)}{\ln^2R}\int_{\{R\le\rho\le R^2\}}\frac{1+|\nabla u|}{\rho^2}\dx .
\end{equation}

\paragraph{Step 5: Area-type estimate.}
We show that for all $s>0$
\begin{equation}\label{eq:area}
\int_{\{|x|<s,\,|u|<s\}}(1+|\nabla u|)\dx\le C_0s^2,\qquad C_0:=\frac{4\pi M}{c_2}+2\pi .
\end{equation}
To this end let $\zeta$ be Lipschitz continuous with $0\le\zeta\le1$, $\zeta=1$ on $B_s(0)$, $\zeta=0$ outside $B_{2s}(0)$ and $|\nabla\zeta|\le1/s$, and let $T:=\max(-s,\min(u,s))$. Testing $\dive V=0$ with $\zeta T$ yields, by \eqref{eq:i},
\[
\int_{\{|u|<s\}}\zeta\,V\cdot\nabla u\dx=-\int_{\R^2} T\,V\cdot\nabla\zeta\dx\le s\cdot M\cdot\frac1s\cdot4\pi s^2=4\pi Ms^2 .
\]
Since $V\cdot\nabla u\ge0$, the domain of integration on the left-hand side may be restricted to $B_s(0)\cap\{|u|<s\}$. With \eqref{eq:ii} it follows that
\[
c_2\int_{B_s(0)\cap\{|u|<s\}}(|\nabla u|-1)\dx\le4\pi Ms^2,
\]
and hence \eqref{eq:area}.

We now cover $\{R\le\rho\le R^2\}$ by the shells $\{2^jR\le\rho<2^{j+1}R\}$, $j=0,1,\dots$ Each shell is contained in $\{|x|<s,\,|u|<s\}$ with $s=2^{j+1}R$ and therefore contributes at most $C_0s^2/(2^jR)^2=4C_0$ to the integral on the right-hand side of \eqref{eq:prearea}. At most $1+\ln R/\ln2$ shells are needed, and $1+\ln R/\ln2\le3\ln R$ since $R\ge2$. Hence
\[
\int_{\{\rho<R\}}F\dx\le\frac{96\,\Omega^2(c_1+1)C_0}{\ln R}\longrightarrow0\qquad(R\to\infty).
\]
Since $F$ is continuous and nonnegative, it follows that $F\equiv0$.

\paragraph{Step 6: Conclusion.}
Let $W:=\{\nabla u\ne0\}$; this set is open. On $W$ we have, by \eqref{eq:F}, $0=F\ge\omega(r)\,\delta\,A\tau\cdot\tau$ with $\omega(r)>0$ and $A\tau\cdot\tau>0$, hence $\delta=0$. By \eqref{eq:B} we then have $HAH=0$, and since $A$ is positive definite on $W$, it follows that $H=0$ on $W$.

If $W=\emptyset$, then $\nabla u\equiv0$. Otherwise let $W_0$ be a connected component of $W$. There $\nabla u$ is constant, i.e. equal to some vector $a\ne0$, and by continuity $\nabla u=a$ on $\partial W_0$ as well. Hence $\partial W_0\subset W$, and since $W_0$ is a component of the open set $W$, it follows that $\partial W_0=\emptyset$. Therefore $W_0=\R^2$ and $\nabla u\equiv a$. In both cases $u$ is affine. \qed

\section{Remarks on the linear growth of \texorpdfstring{$f$}{f}}\label{sec:growth}

We already noted that densities $f$ as considered in Theorem~\ref{thm:main} are of linear growth. This will be made precise in

\begin{lemma}\label{lem:growth}
Let $n\ge2$ and $f\in C^2(\R^n)$.
\begin{enumerate}[label=(\alph*),leftmargin=*]
\item Suppose that there is a constant $c_1>0$ with
\begin{equation}\label{eq:L1}
0\le D^2f(p)(q,q)\le c_1\frac{|q|^2}{1+|p|}\qquad\text{for all }p,q\in\R^n .
\end{equation}
Then it holds $\nabla f\in L^\infty(\R^n,\R^n)$, more precisely we have
\begin{equation}\label{eq:L2}
|\nabla f(p)-\nabla f(0)|\le\pi c_1\qquad\text{for all }p\in\R^n .
\end{equation}
\item In addition to \eqref{eq:L1} let $\nabla f(0)=0$ and assume
\begin{equation}\label{eq:L3}
0<D^2f(p)(q,q)\qquad\text{for all }p,q\in\R^n\setminus\{0\}.
\end{equation}
Then there are constants $c_2,c_3>0$ with
\begin{equation}\label{eq:L4}
c_2(|p|-1)\le f(p)-f(0)\le c_3|p|\qquad\text{for all }p\in\R^n .
\end{equation}
One can choose $c_2=\min_{|e|=1}f(e)-f(0)$ and $c_3=\pi c_1$.
\item If, in addition to the assumptions of (b), $f(0)\ge0$, then we get
\begin{equation}\label{eq:L5}
c_2(|p|-1)\le f(p)\le c_3'(|p|+1)\qquad\text{for all }p\in\R^n
\end{equation}
with $c_3':=\max\{\pi c_1,f(0)\}$.
\end{enumerate}
\end{lemma}

\begin{proof}
(a) By \eqref{eq:L1} the matrix $D^2f(p)$ is symmetric and positive semidefinite, hence its operator norm satisfies
\[
\|D^2f(p)\|=\sup_{|q|=1}D^2f(p)(q,q)\le\frac{c_1}{1+|p|}.
\]
Let $p\ne0$, $R:=|p|$ and $v\in\R^n$ with $|v|=1$. Since $n\ge2$, the points $p$ and $-Rv$ can be joined on $\partial B_R(0)$ by an arc of a great circle of length at most $\pi R$. Integrating $D^2f$ along this arc we obtain
\[
|\nabla f(p)-\nabla f(-Rv)|\le\pi R\,\frac{c_1}{1+R}\le\pi c_1 .
\]
Moreover, the function $t\mapsto\nabla f(tv)\cdot v$ has the derivative $D^2f(tv)(v,v)\ge0$ and is therefore nondecreasing; in particular, we get $\nabla f(-Rv)\cdot v\le\nabla f(0)\cdot v$. Together this gives
\[
\nabla f(p)\cdot v\le\nabla f(-Rv)\cdot v+\pi c_1\le\nabla f(0)\cdot v+\pi c_1 .
\]
Taking the supremum over all unit vectors $v$ we arrive at \eqref{eq:L2}.

(b) Set $\tilde f:=f-f(0)$. Then it holds $\tilde f(0)=0$ and $\nabla\tilde f(0)=0$. By (a) we have $|\nabla\tilde f|=|\nabla f|\le\pi c_1$, hence $\tilde f(p)\le\pi c_1|p|$, which is the upper bound. For the lower bound we use Taylor's formula
\[
\tilde f(p)=\int_0^1(1-t)\,D^2f(tp)(p,p)\,dt .
\]
By \eqref{eq:L1} we have $\tilde f\ge0$, and by \eqref{eq:L3} we have $\tilde f(p)>0$ for $p\ne0$. Since $\tilde f$ is continuous and the unit sphere is compact, it follows that $c_2:=\min_{|e|=1}\tilde f(e)>0$. If $|p|\le1$, then $\tilde f(p)\ge0\ge c_2(|p|-1)$. If $|p|>1$, let $e:=p/|p|$. The convexity of $\tilde f$ and $\tilde f(0)=0$ imply $c_2\le\tilde f(e)\le\tilde f(p)/|p|$, thus $\tilde f(p)\ge c_2|p|\ge c_2(|p|-1)$. This proves \eqref{eq:L4}.

(c) From $f(0)\ge0$ we get $f\ge\tilde f$ and therefore the lower bound in \eqref{eq:L5}. The upper bound follows from $f(p)\le f(0)+\pi c_1|p|\le c_3'(|p|+1)$.
\end{proof}

\begin{remark}\label{rem:normalization}
\begin{enumerate}[label=(\alph*),leftmargin=*]
\item The condition $\nabla f(0)=0$ is not an essential restriction: in the general case one applies Lemma~\ref{lem:growth}(b) to $f(p)-\nabla f(0)\cdot p$, since \eqref{eq:L1} and \eqref{eq:L3} are preserved if a linear function is subtracted. The same is true for \eqref{eq:int} and for equation \eqref{eq:pde}, so that Theorem~\ref{thm:main} holds without this normalization. In Lemma~\ref{lem:growth}(b), however, it cannot simply be omitted: the function $f(p)=\sqrt{1+|p|^2}+2p_1$ satisfies \eqref{eq:L1} and \eqref{eq:L3}, but $f(-te_1)\to-\infty$ as $t\to\infty$, where $e_1:=(1,0,\dots,0)$.
\item The assumption $n\ge2$ is necessary: for $n=1$ the function
\[
f(t)=(1+|t|)\ln(1+|t|)-|t|,\qquad f''(t)=\frac1{1+|t|},
\]
satisfies \eqref{eq:L1}, \eqref{eq:L3} and $f(0)=f'(0)=0$. But $f'(t)=\operatorname{sgn}(t)\ln(1+|t|)$ is unbounded, so that \eqref{eq:L2} and the upper bound in \eqref{eq:L4} are violated.
\end{enumerate}
\end{remark}

\bigskip
\noindent\textbf{Funding.} Open Access funding enabled and organized by Projekt DEAL.

\medskip
\noindent\textbf{Data availability.} No additional data are involved.

\medskip
\noindent\textbf{Declarations}

\smallskip
\noindent\textbf{Conflict of interest.} The author states that there is no conflict of interest.

\bigskip
\noindent Martin Fuchs\\
Department of Mathematics, Saarland University\\
P.O. Box 151150, 66041 Saarbr\"ucken, Germany\\
\texttt{fuchs@math.uni-sb.de}

\end{document}